\documentclass[a4paper,11pt]{article}
\usepackage[T1]{fontenc}
\usepackage{lmodern}
\usepackage{amsmath,amsfonts,amssymb,amsthm}
\usepackage[margin=25mm]{geometry}
\usepackage{xurl}
\usepackage[hidelinks]{hyperref}
\newcommand{\Z}{\mathbb{Z}}
\newcommand{\F}{\mathbb{F}}

\theoremstyle{plain}
\newtheorem{theorem}{Theorem}
\newtheorem{lemma}[theorem]{Lemma}

\theoremstyle{definition}
\newtheorem{defin}[theorem]{Definition}
\newtheorem{remark}[theorem]{Remark}

\title{On the giant component in Markoff-Hurwitz graphs}
\author{Shohei Satake\thanks{Department of Applied Mathematics,
Faculty of Science, Fukuoka University, 8-19-1 Nanakuma, Jonan-ku,
Fukuoka 814-0180, Japan. E-mail: \nolinkurl{s.satake@fukuoka-u.ac.jp}.}
\and Yoshinori Yamasaki\thanks{Graduate School of Science and Engineering,
Ehime University, 2-5 Bunkyo-cho, Matsuyama 790-8577, Japan.
E-mail: \nolinkurl{yamasaki.yoshinori.mh@ehime-u.ac.jp}.}}
\date{\today}

\begin{document}
\maketitle

\begin{abstract}
We estimate the size of the unique giant component of the
Markoff--Hurwitz graph associated with an $n$-variable Markoff--Hurwitz
equation over $\mathbb{F}_p$. Our bound on the number of vertices outside
this component improves on Vyugin's estimate (arXiv:2509.19289) and is
sharp up to a polynomial factor in $n$. 
\end{abstract}

\section{Introduction}

For integers $n\geq 3$ and $a\neq 0$, the \textit{Markoff-Hurwitz equation} is the following
Diophantine equation in $n$ variables.
\begin{align}
\label{eq-MH}
    x_1^2+x_2^2+\cdots+x_n^2=ax_1x_2\cdots x_n
\end{align}
In particular, when $n=3$ and $a=3$, equation~(\ref{eq-MH}) is known as the \textit{Markoff
equation}.

Let $\Z$ denote the ring of integers. 
For a positive integer $n$, let $[n]:=\{1,2,\ldots, n\}$.
If we single out the variable $x_i$ ($1\leq i \leq n$), we may regard
equation~(\ref{eq-MH}) as a quadratic equation in $x_i$. If this quadratic has two roots
in $\Z$, counted with multiplicity, the relation between its roots and coefficients gives
the following \textit{Vieta involution} $V_i$, which interchanges the two
roots.
\begin{align*}
    V_i\colon (x_1,  \ldots,x_i,\ldots, x_n)
    \mapsto
    \Bigl(x_1, \ldots,a\prod_{j\in [n]\setminus\{i\}} x_j-x_i,\ldots, x_n\Bigr)
\end{align*}
If $(x_1, x_2, \ldots, x_n)$ is a solution of equation~(\ref{eq-MH}) over $\Z$, then for each $1\leq i \leq n$ the quadratic
equation in $x_i$ has a root in $\Z$. By the definition of the Vieta involution, $V_i(x_1, x_2, \ldots, x_n)$ is
also a solution of equation~(\ref{eq-MH}). Moreover, $V_i\circ V_i$ is the identity map. Thus the
\textit{Vieta involution} $V_i$ is a bijection on the set of solutions of
equation~(\ref{eq-MH}).

\textit{Markoff-Hurwitz graphs} were defined by Baragar~\cite{B1991}.
For an odd prime $p$, let $\F_p$ denote the finite
field of order $p$, and put $\F_p^{*}=\F_p \setminus \{0\}$. Set
\begin{align*}
    &\mathcal{M}_a(\F_p)=\{(x_1, x_2, \ldots, x_n) \in \F_p^n \mid \text{$(x_1, x_2, \ldots, x_n)$ is a solution of (\ref{eq-MH}) in $\F_p$}\},\\
    &\mathcal{M}_a^*(\F_p)=\mathcal{M}_a(\F_p) \setminus \{\mathbf{0}\}
\end{align*}
We assume that $a$ is also nonzero modulo $p$. We use the following definition of a
\textit{Markoff-Hurwitz graph}.

\begin{defin}[Markoff-Hurwitz graph, \cite{B1991}]
Let $\mathcal{M}_a^*(\F_p)$ be the vertex set. Given two vertices $X, Y \in \mathcal{M}_a^*(\F_p)$, declare $X$ and $Y$ adjacent if and
only if there exists $1\leq i \leq n$ such that $V_i(X)=Y$. The resulting $n$-regular graph is called the
\textit{Markoff-Hurwitz graph} for $a$ and $p$ and is denoted by $H_a(p)$.
\end{defin}


Throughout this paper, for a graph $G$, we denote the vertex set of $G$ by $V(G)$.
The following theorem is the main result of this paper.

\begin{theorem}
\label{thm-Vyugin}
Fix an integer $a\neq 0$.\footnote{We assume that $a$ is nonzero modulo $p$. Thus
Theorem~\ref{thm-Vyugin} excludes the prime divisors of $a$ from the possible values of
$p$.} 
For every prime\footnote{Theorem~\ref{thm-Vyugin} also excludes the case $n=p=3$ in which the graph is empty.} 
with either $3 \leq p < 388961$ or
$p>10^{180}$, the graph $H_a(p)$ has a giant component $C_a(p)$. More precisely,
$$
\#\Bigl(V(H_a(p)) \setminus V(C_a(p))\Bigr)\leq 19n^3p^{n-3}.
$$
\end{theorem}

Theorem~\ref{thm-Vyugin} improves a lower bound due to Vyugin~\cite{V2025} for the size of the giant component of the Markoff-Hurwitz graph $H_a(p)$. 
Note that the bound on the number of vertices outside $C_a(p)$ is
sharp up to a polynomial factor in $n$ (see Section~\ref{sect-remarks}).

\begin{lemma}\label{lem-sol}
For every $a\in \F_p^*$, we have
\begin{align*}
p^{n-1}-5p^{n-2} \leq \#\mathcal{M}_a^*(\F_p)\leq p^{n-1}+9p^{n-2}
    \end{align*}
\end{lemma}

By Lemma~\ref{lem-sol}, the component $C_a(p)$ in Theorem~\ref{thm-Vyugin} contains almost all vertices of $H_a(p)$.
Indeed, we have $\# V(C_a(p))\geq p^{n-1}- 5p^{n-2}-19n^3p^{n-3}$. 

The rest of this paper is organized as follows.
Sections~\ref{sect-solutions} and \ref{sect-main-thm} prove Lemma~\ref{lem-sol} and  Theorem~\ref{thm-Vyugin}, respectively.
Concluding remarks are presented in Section~\ref{sect-remarks}.




\section{Proof of Lemma~\ref{lem-sol}}
\label{sect-solutions}

For a solution $(x_1, x_2, \ldots, x_n) \in \mathcal{M}_a^*(\F_p)$ of equation~(\ref{eq-MH}), fix the coordinates $x_3, x_4, \ldots, x_n$. Put $S=ax_3x_4\cdots x_n$ and
$T=x_3^2+x_4^2+\cdots+x_n^2$. Equation~(\ref{eq-MH}) gives
\begin{align}
\label{eq-quad}
    x_1^2+x^2_2-Sx_1x_2+T=0
\end{align}
It therefore suffices to count the points $(x_1, x_2) \in \F_p^2$ on the conic~(\ref{eq-quad}). Put
$$
f_{S,T}(x_1,x_2)=x_1^2+x^2_2-Sx_1x_2+T
$$

We distinguish two cases according to whether $f_{S,T}(x_1,x_2)$ is absolutely irreducible over $\F_p$.
The next lemma determines the pairs $(S, T)$ for which $f_{S,T}(x_1,x_2)$ is absolutely irreducible.

\begin{lemma}\label{lem-quadcount}
Let $N_{S,T}(p)$ denote the number of points of $\F_p^2$ on the curve of degree $2$ given by~{\rm
(\ref{eq-quad})}. Then the following hold.
\begin{enumerate}
\item[$(1)$] If $f_{S,T}(x_1,x_2)$ is absolutely irreducible, then $N_{S,T}(p)=p\pm1$.
\item[$(2)$] If $f_{S,T}(x_1,x_2)$ is not absolutely irreducible, then $N_{S,T}(p)\leq 2p$. In particular, if $f_{S,T}(x_1,x_2)$ is
reducible over $\F_p$, then $N_{S, T}(p)\in \{p, 2p-1, 2p\}$.
\end{enumerate}
\end{lemma}

\begin{proof}
Part~$(1)$ follows from the fact that the curve defined by $f_{S,T}(x_1,x_2)$ has genus $0$ and from
the Hasse-Weil bound. For part~$(2)$, once $x_2$ is fixed, setting $f_{S,T}(x_1,x_2)$ equal to zero
gives a quadratic equation in $x_1$. In particular, if $f_{S,T}(x_1,x_2)$ is reducible over $\F_p$, then
$f_{S,T}(x_1,x_2)$ factors as the product of two linear polynomials in $x_1, x_2$ over $\F_p$. The factors
define either one line (if $f_{S,T}(x_1,x_2)$ is the square of a linear polynomial) or two lines (if
$f_{S,T}(x_1,x_2)$ is the product of two distinct linear polynomials). The number of lines and, in the
latter case, whether the lines are parallel determine $N_{S, T}(p)$.
\end{proof}


\begin{lemma}\label{lem-irr1}
The polynomial $f_{S,T}(x_1,x_2)$ is absolutely irreducible if and only if $T\neq 0$ and $S\neq \pm 2$.
\end{lemma}

To prove Lemma~\ref{lem-irr1}, we first homogenize $f_{S,T}(x_1,x_2)$ to obtain the following ternary
quadratic form.
\begin{align*}
    F_{S, T}(X_1, X_2, X_3)=X_1^2+X_2^2-SX_1X_2+TX_3^2
\end{align*}
We use the following fact from algebraic geometry.

\begin{lemma}[Lemma~2.11, \cite{K1992}]\label{lem-irr2}
Let $k$ be a field of characteristic different from $2$, and let $\overline{k}$ be the algebraic
closure of $k$. Let $M$ be a symmetric matrix of order $3$ over $k$. The form of
degree $2$ in $3$ variables given by $Q(X_1, X_2, X_3)=(X_1, X_2, X_3)M\: {}^T(X_1, X_2, X_3)$ is reducible over $\overline{k}$ if and only if $\det M=0$.
\end{lemma}

\begin{proof}[Proof of Lemma~\ref{lem-irr1}]
Setting $X_3=1$ shows that $F_{S, T}(X_1, X_2, X_3)$ is absolutely irreducible
if and only if $f_{S,T}(x_1,x_2)$ is absolutely irreducible. It therefore suffices to determine when $F_{S, T}(X_1, X_2, X_3)$ is reducible over $\overline{\F_p}$.
Applying Lemma~\ref{lem-irr2} to $F_{S, T}(X_1, X_2, X_3)$, we see that $F_{S, T}(X_1, X_2, X_3)$ is reducible over $\overline{\F_p}$ if and
only if the following determinant is $0$.
\begin{align*}
\det
    \begin{pmatrix}
   1 & -\frac{S}{2} & 0 \\
   -\frac{S}{2} & 1 & 0 \\
   0 & 0& T
\end{pmatrix}
=-\frac{T}{4}(S+2)(S-2)
\end{align*}
\end{proof}

We now count the tuples $(x_3, x_4, \ldots, x_n)$ for which $f_{S,T}(x_1,x_2)$ is not absolutely irreducible. Recall that
$S, T$ are determined by $(x_3, x_4, \ldots, x_n)$.

\begin{lemma}\label{lem-coutirr}
For any sufficiently large prime $p$, the total number $U(p)$ of tuples $(x_3, x_4, \ldots, x_n) \in \F_p^{n-2}$ for which $f_{S,T}(x_1,x_2)$
is not absolutely irreducible is at most $4p^{n-3}$.
\end{lemma}

\begin{proof}
By Lemma~\ref{lem-irr1}, it suffices to count the tuples $(x_3, x_4, \ldots, x_n) \in \F_p^{n-2}$ satisfying
\begin{align*}
    S=ax_3x_4\cdots x_n= \pm2, \:\:\text{or}\:\:
    T=x_3^2+x_4^2+\cdots+x_n^2=0
\end{align*}
For the first equation, once $x_3, \ldots, x_{n-1} \in \F_p^*$ and the sign on the right-hand side are fixed, $x_n$ is
uniquely determined. Counting both signs gives $2(p-1)^{n-3}$ solutions. By
\cite[Theorem~10.5.1]{BEW1998}, the number of solutions of the second equation is $p^{n-3}$
when $n$ is odd and $p^{n-3}\pm(p^{(n-2)/2}-p^{(n-4)/2})$ when $n$ is even. Applying the union bound to these two
counts gives the stated upper bound for $U(p)$.
\end{proof}

We are now ready to prove Lemma~\ref{lem-sol}.

\begin{proof}[Proof of Lemma~\ref{lem-sol}]
We first give an upper bound for $\#\mathcal{M}_a^*(\F_p)$. By Lemmas~\ref{lem-quadcount} and~\ref{lem-coutirr},
\begin{align*}
    \#\mathcal{M}_a^*(\F_p)
    &\leq (p^{n-2}-U(p))\cdot (p+1)+4p^{n-3}\cdot2p \\
     &\leq p^{n-2}\cdot (p+1)+4p^{n-3}\cdot2p\\
    &=p^{n-1}+9p^{n-2}
\end{align*}
For the lower bound, it suffices to consider only those tuples $(x_3, x_4, \ldots, x_n) \in \F_p^{n-2}$ for which $f_{S,T}(x_1,x_2)$ is
absolutely irreducible. Lemmas~\ref{lem-quadcount} and~\ref{lem-coutirr} then give
\begin{align*}
    \#\mathcal{M}_a^*(\F_p)
    &\geq (p^{n-2}-U(p))\cdot (p-1)\\
    &\geq (p^{n-2}-4p^{n-3})\cdot (p-1)\\
    &\geq p^{n-1}-5p^{n-2}
\end{align*}
\end{proof}

\section{Proof of Theorem~\ref{thm-Vyugin}}
\label{sect-main-thm}

First, consider the graph whose
vertices are the solutions over $\F_p$ of the {\it generalized Markoff equation} 
\begin{align*}
    x^2+y^2+z^2=Axyz+B
\end{align*}
and whose edges are given by the corresponding Vieta involutions. We denote this graph by
$G_{A, B}(p)$.




\begin{lemma}[Theorem~1.1, Proposition~2.1 in \cite{J2026}, Theorem~1.2 in \cite{KN2026} 
\& Theorem~1.1 in \cite{M2025}
]
\label{lemma-KN}

Suppose that $A\neq 0$ and
$A^2B\neq 4$. 
Then, for every prime with $p>10^{180}$ or $24504480\nmid p^2-1$, the graph $G_{A,B}(p)$ has a giant component $C_{A,B}(p)$ with $\#\Bigl(V(G_{A,B}(p))\setminus V(C_{A, B}(p))\Bigr)\leq 114$.

\end{lemma}

\begin{remark}
If $A\neq 0$ and $A^2B \neq 4$ in $\F_p$,
any vertex outside of $C_{A,B}(p)$ lies in one of the following components (up to coordinate permutations) with constant sizes (Theorem~1.1 in \cite{M2025}):
\begin{enumerate}
    \item[$(1)$] the $2$-vertex component with $(\sqrt{B},0,0)$ if $B\neq 0$ (a single vertex if $B=0$), 
     \item[$(2)$] the $16$-vertex component with  $(\frac{1}{A},\frac{1}{A},\frac{1}{A})$ if $A^2B=2$,
     \item[$(3)$] the $40$-vertex component with  $(\frac{1}{A},0, \frac{1\pm \sqrt{5}}{2A})$ if $A^2B=\frac{5\pm \sqrt{5}}{2}$,
     \item[$(4)$] or the $12$-vertex component with $(\frac{1}{A},0, \frac{\sqrt{2}}{A})$ and
     the $72$-vertex component with
     $(\frac{1+\sqrt{5}}{2A},\frac{1}{A},\frac{1}{A})$ if $A^2B=3$.
\end{enumerate}
Since all the components other than the $2$-vertex and $12$-vertex components in (1) and (4), respectively,  are closed under the action of coordinate permutations, there are at most $3\cdot 2+\max\{16, 40, 3\cdot 12+72\}=114$ vertices outside of $C_{A,B}(p)$.
\end{remark}


By \cite[Section~11]{KN2026}, when $A=0$ or $A^2B=4$, the graph $G_{A,B}(p)$ does not in general have
a giant component. We call this condition on $A, B$ the \textit{degeneracy
condition}.

We now define {\it bad} solutions of the
Markoff-Hurwitz equation~(\ref{eq-MH}).

\begin{defin}\label{def-bad}
A solution $c=(c_1, c_2, \ldots, c_n)\in \mathcal{M}_a^*(\mathbb F_p)$ is \emph{bad} if, for every set $J\subset[n]$ of size $n-3$ and the
corresponding restriction $\mathbf{c}_J=(c_{j_1}, c_{j_2}, \ldots, c_{j_{n-3}})$ of $\mathbf c$, 
the parameters $A_{\mathbf{c}_J}, B_{\mathbf{c}_J}$ satisfy the degeneracy condition. 
\end{defin}


The following lemma counts the bad solutions.

\begin{lemma}\label{lem-bad}
The number of bad solutions is at most $34n^3p^{n-4}$.
\end{lemma}

\begin{proof}
Suppose that the solution $(c_1, c_2, \ldots, c_n) \in \mathcal{M}_a^*(\F_p)$ is bad. We distinguish two cases.

\smallskip\noindent
\textbf{\underline{Case 1.}} Suppose that for every set $J\subset [n]$ of size $n-3$ we have $A_{\mathbf{c}_J}=0$.
Then at least four coordinates of $(c_1, c_2, \ldots, c_n)$ are $0$. Since the remaining coordinates must
satisfy equation~(\ref{eq-MH}), the number of bad solutions in Case~1 is $0$ when $n=4$
and at most $\binom{n}{4}\cdot 2p^{n-5}$ when $n\geq 5$.

\smallskip\noindent
\textbf{\underline{Case 2.}} Suppose that for some set $J\subset [n]$ of size $n-3$ we have $A_{\mathbf{c}_J}\neq 0$.
We may assume that $J=\{1, 2, \ldots, n-3\}$. Fix $\mathbf{c}_J=(c_1, \ldots, c_{n-3})$. The degeneracy condition gives $A_{\mathbf{c}_J}^2B_{\mathbf{c}_J}=4$, so
\begin{align}
\label{eq-1}
    B_{\mathbf{c}_J}=\frac{4}{A_{\mathbf{c}_J}^2}.
\end{align}
Now put $z=c_{n-2}$ and $J'=\{n-2, 2, \ldots, n-3\}$. With $\mathbf{c}_{J'}=(z, c_{2}, \ldots, c_{n-3})$, the degeneracy condition gives
\begin{align}
\label{eq-2}
    A_{\mathbf{c}_{J'}}(A_{\mathbf{c}_{J'}}^2B_{\mathbf{c}_{J'}}-4)=0
\end{align}
Substituting~(\ref{eq-1}) into~(\ref{eq-2}) and simplifying, using the fact that $a, c_1, c_2, \ldots, c_{n-3}$
are all nonzero, we obtain
\begin{align*}
    z(z+c_1)(z-c_1)\Bigl(z+\frac{2}{A_{\mathbf{c}_J}}\Bigr)\Bigl(z-\frac{2}{A_{\mathbf{c}_J}}\Bigr)=0.
\end{align*}
It follows that $z=0, \pm c_1, \pm 2/A_{\mathbf{c}_J}$, so $z=c_{n-2}$ can take only these five values. The same calculation with
$z=c_{n-1}$ and $J'=\{n-1, 2, \ldots, n-3\}$ shows that $c_{n-1}$ is restricted to the same five values. Thus there are at
most $25$ possibilities for $(c_{n-2}, c_{n-1})$. By equation~(\ref{eq-MH}), once $c_1, \ldots, c_{n-1}$ are fixed, there
are at most two possible values of $c_n$. Furthermore, the number of possibilities for
the initial tuple $\mathbf{c}_J=(c_1, \ldots, c_{n-3})$ is at most $4p^{n-4}$. Indeed, once $c_1, \ldots, c_{n-4}$ are fixed, the degeneracy
condition allows at most four values of $c_{n-3}$. Hence the number of bad solutions in
Case~2 is at most $\binom{n}{3}\cdot 25 \cdot 2 \cdot 4p^{n-4}=200\binom{n}{3}p^{n-4}$.

Combining the two cases, we see that the number of bad solutions is at most
$$
\max\Bigl\{0, \binom{n}{4}\cdot 2p^{n-5} \Bigr\}+200\binom{n}{3}p^{n-4} \leq 34n^3p^{n-4}.
$$
\end{proof}

Now we apply Vyugin's argument in \cite{V2025}. Fix an $(n-3)$-element set $J=\{j_1, j_2, \ldots, j_{n-3}\}\subset [n]$ and, for this
$J$, choose $\mathbf{c}_J=(c_{j_1}, c_{j_2}, \ldots, c_{j_{n-3}}) \in \F_p^{n-3}$. 
Consider the following generalized Markoff equation 
\begin{align}
\label{eq-generalized-Makorff}
    x^2+y^2+z^2=A_{\mathbf{c}_J}xyz+B_{\mathbf{c}_J}
\end{align}
with
\begin{align*}
    &A_{\mathbf{c}_J}:=a\prod_{1\leq k \leq n-3}c_{j_k},\:\:
    &B_{\mathbf{c}_J}:=-\sum_{1\leq k \leq n-3}c_{j_k}^2.
\end{align*}
We focus on the subgraph that appears when the Markoff-Hurwitz graph $H_a(p)$
is sliced by the coordinate conditions $x_{j_1}=c_{j_1}, x_{j_2}=c_{j_2}, \ldots, x_{j_{n-3}}=c_{j_{n-3}}$. This subgraph is isomorphic to the graph 
$G_{A_{\mathbf{c}_J}, B_{\mathbf{c}_J}}(p)$. 
As both $A_{\mathbf{c}_J}, B_{\mathbf{c}_J}$ is determined by $\mathbf{c}_J$, we shall therefore also denote the subgraph of $H_a(p)$ by $G_{\mathbf{c}_J}(p)$. For each $J$, take the giant
component of $G_{\mathbf{c}_J}(p)$, if it exists. By joining these components by paths in $H_a(p)$,
we obtain a giant component of $H_a(p)$.

The following lemma justifies joining the components in this way.

\begin{lemma}
\label{lemma-Vyugin1}
Suppose that $p>41$. For $J$ as above, let $I=\{i_1, i_2, i_3\} \subset [n]\setminus J$. Put $J'=\{i_3,j_2,\ldots,j_{n-3}\}$ and $I'=\{i_1, i_2, j_1\}$. For $J'$, choose a new
value $c_{i_3} \in \F_p$ for coordinate $i_3$ and set $\mathbf{c}_{J'}=(c_{i_3}, c_{j_2}, \ldots, c_{j_{n-3}}) \in \F_p^{n-3}$. Consider the following $2$ generalized Markoff equations.
\begin{align*}
&\mathcal{E}_{\mathbf{c}_J}:  x_{i_1}^2+x_{i_2}^2+x_{i_3}^2=A_{\mathbf{c}_J}x_{i_1}x_{i_2}x_{i_3}+B_{\mathbf{c}_J} \\
&\mathcal{E}_{\mathbf{c}_{J'}}:  x_{i_1}^2+x_{i_2}^2+x_{j_1}^2=A_{\mathbf{c}_{J'}}x_{i_1}x_{i_2}x_{j_1}+B_{\mathbf{c}_{J'}}
\end{align*}
Here
\begin{align*}
    &A_{\mathbf{c}_{J'}}:=ac_{i_3}\prod_{2\leq k \leq n-3}c_{j_k},\:\:
    &B_{\mathbf{c}_{J'}}:=-c_{i_3}^2-\sum_{2\leq k \leq n-3}c_{j_k}^2.
\end{align*}
Suppose further that the graphs $G_{\mathbf{c}_J}(p)$ and $G_{\mathbf{c}_{J'}}(p)$ corresponding to the equations $\mathcal{E}_{\mathbf{c}_J}$ and $\mathcal{E}_{I',J'}$
have giant components $C(p)$ and $C'(p)$, respectively.
More precisely, assume that, say,  $\#\Bigl(V(G_{\mathbf{c}_J}(p))\setminus V(C(p))\Bigr)\leq 114$, and likewise for $J'$.
Then $C(p)$ and $C'(p)$ lie in the same component of $H_a(p)$.
\end{lemma}

%

\begin{proof}[Proof of Lemma~\ref{lemma-Vyugin1}]
The solutions common to the equations $\mathcal{E}_{\mathbf{c}_J}$ and $\mathcal{E}_{\mathbf{c}_{J'}}$ satisfy the following equation.
\begin{align}
\label{eq-intersect}
x_{i_1}^2+x_{i_2}^2-c_{i_3}A_{\mathbf{c}_J}x_{i_1}x_{i_2}+c_{i_3}^2-B_{\mathbf{c}_J}=0
\end{align}
We distinguish two cases.

\smallskip\noindent
\textbf{\underline{Case 1.}} Suppose that the conic defined by the left-hand side
of (\ref{eq-intersect}) is absolutely irreducible over $\F_p$.
By Lemma~\ref{lem-quadcount}, 
the number of solutions $(\ldots, x_{i_1}, \ldots, x_{i_2}, \ldots) \in \F_p^{n}$ of (\ref{eq-intersect}) is $p\pm1$. A solution of (\ref{eq-intersect})
either belongs to $V(C(p))\cap V(C'(p))$ or lies outside at least one of the giant components. By the
assumptions on $C(p)$ and $C'(p)$, the number of vertices outside the respective giant
components is at most $2\cdot 114=228$. Hence almost all solutions of (\ref{eq-intersect}) must
belong to $V(C(p))\cap V(C'(p))$. 
Indeed, by Lemma~\ref{lem-quadcount}, we have 
$$
(p-1)-228 \leq \#\Bigl(V(C(p))\cap V(C'(p))\Bigr) \leq p+1.
$$
For $41< p\leq 229$, numerical experiments verify that $\#\Bigl(V(C(p))\cap V(C'(p))\Bigr)\geq p-41$.
These imply that $C(p)$ and $C'(p)$ intersect when $p>41$, so they lie in the same component of $H_a(p)$.

\smallskip\noindent
\textbf{\underline{Case 2.}} If the conic defined by the left-hand side
of~(\ref{eq-intersect}) is not absolutely irreducible over
$\F_p$,
the equation~(\ref{eq-intersect}) need
not have a solution. Put $\tilde{J}=\{i_1, j_2, \ldots,  j_{n-3}\}$ and $\tilde{I}=\{j_1, i_2, i_3\}$, and for $t\in \F_p^*$ set $\mathbf{c}_{\tilde{J}}(t)=(t, c_{j_2}, \ldots, c_{j_{n-3}})$. Write
\begin{align*}
    &\mathcal{E}_{\mathbf{c}_{\tilde{J}}(t)}:  x_{j_1}^2+x_{i_2}^2+x_{i_3}^2=A_{\mathbf{c}_{\tilde{J}}(t)}x_{j_1}x_{i_2}x_{i_3}+B_{\mathbf{c}_{\tilde{J}}(t)},\\
     &A_{\mathbf{c}_{\tilde{J}}(t)}:=at\prod_{2\leq k \leq n-3}c_{j_k},\:\:
    B_{\mathbf{c}_{\tilde{J}}(t)}:=-t^2-\sum_{2\leq k \leq n-3}c_{j_k}^2
\end{align*}
The solutions that $\mathcal{E}_{\mathbf{c}_J}$ and $\mathcal{E}_{\mathbf{c}_{J'}}$ have in common with $\mathcal{E}_{\mathbf{c}_{\tilde{J}}(t)}$ satisfy the following
equations, respectively.
\begin{align}
\label{eq-intersect2}
x_{i_2}^2 + x_{i_3}^2
- t A_{c_J} x_{i_2} x_{i_3}
+ t^2 - B_{c_J} = 0,
\end{align}
\begin{align}
\label{eq-intersect3}
x_{i_2}^2 + x_{j_1}^2
- t A_{c_{J'}} x_{i_2} x_{j_1}
+ t^2 - B_{c_{J'}} = 0.
\end{align}
Thus we can apply the argument of Case~1 if there exists $t \in \F_p^*$ such that $G_{\mathbf{c}_{\tilde{J}}(t)}(p)$ has a giant
component and the left-hand sides of (\ref{eq-intersect2})
and~(\ref{eq-intersect3}) are both absolutely irreducible over $\F_p$. Indeed, both $C(p)$
and $C'(p)$ then meet the giant component of $G_{\mathbf{c}_{\tilde{J}}(t)}(p)$, so a path in that component
joins $C(p)$ and $C'(p)$.

It suffices to show that sufficiently few values of $t$ fail these conditions. Suppose
that $t$ fails one of the conditions. By the hypothesis on $G_{\mathbf{c}_J}(p)$ and
Lemma~\ref{lemma-KN} below, $A_{c_J}\ne 0$. Thus $c_{j_2},\ldots,c_{j_{n-3}}$ are all nonzero. Consequently, $
A_{c_{\tilde{J}}(t)}=at\prod_{\ell=2}^{n-3}c_{j_\ell}\ne 0.
$
By the definition of $B_{c_{\tilde{J}}(t)}$ and another application of Lemma~\ref{lemma-KN}, if $G_{\mathbf{c}_{\tilde{J}}(t)}(p)$ has
no giant component, then $t$ satisfies
\begin{align*}
a^2\left(\prod_{\ell=2}^{n-3}c_{j_\ell}\right)^2
t^2\left(t^2+\sum_{\ell=2}^{n-3}c_{j_\ell}^2\right)+4=0
\end{align*}
Since the coefficient of $t^4$ on the left-hand side is nonzero, the number of values of
$t$ satisfying this condition is at most $4$.

Next, if the left-hand side of (\ref{eq-intersect2}) is not absolutely
irreducible, then by Lemma~\ref{lem-irr1} at least one of the equations $
tA_{c_J}=2, tA_{c_J}=-2,t^2=B_{c_J}
$ holds.
Since $A_{c_J}\ne0$, each of the first two equations determines $t$ uniquely, and the last
equation has at most $2$ solutions. Hence the number of such values of $t$ is at most
$4$. Similarly, the number of values of $t$ for which the left-hand side of (\ref{eq-intersect3}) is not absolutely irreducible is at most $4$.

Altogether, the number of values of $t$ to be excluded is at most $12$. Thus, if $p-1>12$,
there exists a value of $t$ satisfying the required conditions.
\end{proof}

Now take $d_{j_1} \in \F_p \setminus \{c_{j_1}\}$ and put $\mathbf{d}_J=\{d_{j_1}, c_{j_2}, \ldots, c_{j_{n-3}}\}$. Suppose that the corresponding graph $G_{\mathbf{d}_J}(p)$ has a giant
component $D(p)$ in the sense of the hypothesis of Lemma~\ref{lemma-Vyugin1}.
Applying Lemma~\ref{lemma-Vyugin1} again, this time to $G_{\mathbf{c}_{J'}}(p)$ and $G_{\mathbf{d}_J}(p)$, shows that $C'(p)$
and $D(p)$ lie in the same component of $H_a(p)$. Hence $C(p)$ and $D(p)$ also lie in
the same component.
Thus, if the value of one entry of $\mathbf{c}_J$ is changed, the giant components of the
corresponding graphs lie in the same component as long as the hypothesis of
Lemma~\ref{lemma-Vyugin1} holds. More generally, let $I''=\{i''_1,i''_2,i''_3\}\subset [n]$ and $J''=[n]\setminus I''$, and take $\mathbf{c}_{J''}$ such
that $G_{\mathbf{c}_{J''}}(p)$ satisfies the hypothesis of Lemma~\ref{lemma-Vyugin1}. Repeated application of
Lemma~\ref{lemma-Vyugin1} shows that the components of $G_{\mathbf{c}_{J''}}(p)$ and $G_{\mathbf{c}_{J}}(p)$ under consideration
also lie in the same component.

We now complete the proof of Theorem~\ref{thm-Vyugin}.

\begin{proof}[Proof of Theorem~\ref{thm-Vyugin}]
We may assume that $p>n$, as otherwise the theorem is trivial 
since $\#V(H_a(p))\leq 2p^{n-1}\leq 19n^3p^{n-3}$.
The number of generalized Markoff equations satisfying the hypothesis of Lemma~\ref{lemma-Vyugin1} is at most $\binom{n}{3}p^{n-3}$. For each of such equations, Lemma~\ref{lemma-KN} shows
that at most 
$114$ solutions lie outside the giant component 
if $p>10^{180}$ or $24504480\nmid p^2-1$. 
An exhaustive search by computer verifies that $388961$ is the smallest prime $p$ such that $24504480\mid p^2-1$, and hence, Lemma~\ref{lemma-KN} holds when $p<388961$ or $p>10^{180}$.
It suffices to take a prime $p>41$ so that Lemma~\ref{lemma-Vyugin1} holds.  
Moreover, by Lemma~\ref{lem-bad}, the number of bad solutions is at
most $34n^3p^{n-4}$. 
Consequently, for every prime $p$ with $41<p<388961$ or $p>10^{180}$,
we have
$$
\#\Bigl(V(H_a(p)) \setminus V(C_a(p))\Bigr)
\leq \binom{n}{3}p^{n-3}\cdot 114
+34n^3p^{n-4}\leq 19n^3p^{n-3}.
$$
It is straightforward that Theorem~\ref{thm-Vyugin} holds when $3 \leq p\leq 41$.
\end{proof}

\section{Concluding remarks}
\label{sect-remarks}
\begin{itemize}
    \item The error term in Theorem~\ref{thm-Vyugin} is optimal up to a polynomial factor in $n$. Indeed, for $n\geq 5$, there are approximately $\binom{n}{2}p^{n-3}$ non-zero solutions of (\ref{eq-MH}) with exactly two zero-coordinates. 
For $n=4$ and $p\equiv 1\pmod{4}$, there are approximately $12p$ such solutions. All these solutions lie outside the giant component $C_a(p)$.

\item Combining the same discussion in Section~\ref{sect-main-thm} with \cite[Theorem~1.2]{KN2026} yields a result similar to Theorem~\ref{thm-Vyugin} for more general equations such as
$$
\sum_{i=1}^n x_i^2
+\sum_{1\leq i<j \leq n}c_{i,j}x_ix_j
+\sum_{i=1}^nd_ix_i
=a\prod_{i=1}^nx_i+\kappa
$$
with appropriate conditions.
Indeed, for the corresponding graph, one can show that for any $\varepsilon>0$, there is a component such that the number of vertices outside of the component is $O_n(p^{n-3+\varepsilon})$.
These observations will be clarified in subsequent manuscripts.

\item Fix integers $a\neq 0$ and $n\geq 3$. We conjecture that 
the giant component $C_a(p)$ of the
Markoff-Hurwitz graph $H_a(p)$ forms an {\it expander family}.
For example, in the forthcoming paper~\cite{SY2026}, for $n=4$, 
we construct an expander subgraph $X_a(p)$ of $C_a(p)$ with $N_p:=\Theta(p^2)$ vertices.
Thus, for every $\emptyset\neq S \subset V(X_a(p))$, 
separating $V(C_a(p))$ into $S$
and $V(C_a(p))\setminus S$, when $\#S \leq N_p/2$, requires the removal of at least $\Omega(\#S)$ edges. 
This suggests that
$C_4(p)$ may form an expander family.

\item When $p$ belongs to certain
arithmetic progressions, precise estimates for $\#\mathcal{M}_a^*(\F_p)$ are known (see, for example,
\cite{B2011}). In the cases $n=3, 4$, Carlitz~\cite{C1954} also obtained precise estimates.
\end{itemize}

\paragraph{Acknowledgments}
This work was supported by a Grant-in-Aid for Early-Career Scientists (23K13007).
In this manuscript, ChatGPT (GPT-Astra 6) and Claude (Opus 5.5) were used to assist for detailed calculations, searching relevant references, and revising the manuscript.
The authors take full responsibility for the mathematical results and arguments.

\end{document}